\documentclass[11pt,reqno]{amsart}

\usepackage[margin=1.1in]{geometry}
\usepackage{lmodern}
\usepackage{microtype}
\usepackage{amsmath,amssymb,amsthm,mathtools}
\usepackage{xcolor}
\usepackage{hyperref}

\definecolor{primary}{RGB}{24,62,112}
\hypersetup{
  colorlinks=true,
  linkcolor=primary,
  citecolor=primary,
  urlcolor=primary,
  pdftitle={Every Convex Ternary Sextic Is a Sum of Squares},
  pdfauthor={[Author Name]}
}

\numberwithin{equation}{section}

\newtheorem{theorem}{Theorem}[section]
\newtheorem{proposition}[theorem]{Proposition}
\newtheorem{lemma}[theorem]{Lemma}
\newtheorem{corollary}[theorem]{Corollary}

\theoremstyle{definition}

\theoremstyle{remark}
\newtheorem{remark}[theorem]{Remark}

\newcommand{\R}{\mathbb{R}}
\newcommand{\C}{\mathbb{C}}
\newcommand{\RP}{\mathbb{R}\mathbb{P}}
\newcommand{\CP}{\mathbb{C}\mathbb{P}}
\newcommand{\PP}{\mathbb{P}}
\newcommand{\Sym}{\operatorname{Sym}}
\newcommand{\rank}{\operatorname{rank}}
\newcommand{\sgn}{\operatorname{sgn}}
\newcommand{\Span}{\operatorname{span}}
\newcommand{\ev}{\operatorname{ev}}
\newcommand{\proj}{\operatorname{proj}}
\newcommand{\im}{\operatorname{im}}

\title[Every Convex Ternary Sextic Is a Sum of Squares]{Every Convex Ternary Sextic Is a Sum of Squares}

\author{Yan Mao}
\address{School of Mathematical Sciences, University of Science and Technology of China}
\email{maoyan0445@mail.ustc.edu.cn}
\author{Jie Wang}
\address{State Key Laboratory of Mathematical Sciences, Academy of Mathematics and Systems Science, Chinese Academy of Sciences, Beijing, China}
\email{wangjie212@amss.ac.cn}


\begin{document}

\begin{abstract}
We prove that every convex ternary sextic form over $\R$ is a sum of squares (SOS); that is, $C_{3,6} \subseteq \Sigma_{3,6}$. Together with El Khadir's theorem for quaternary quartics, this resolves both minimal cases of Hilbert's theorem in which nonnegative forms need not be SOS, and shows that convexity enforces an SOS representation strictly beyond the Hilbert regime, even where convex forms fail to be SOS-convex.

Our argument combines an exact Hessian polarization identity for sextics with real algebraic topology on the dual cone $\Sigma_{3,6}^*$. Convexity implies a generalized Cauchy--Schwarz inequality for the $(3,3)$-polarization of a sextic form, yielding a sharp bound along every real cubic-tensor relation. Assuming for contradiction that a convex ternary sextic $f$ is not an SOS, Blekherman's classification of extreme rays of $\Sigma_{3,6}^*$ produces a separating functional of moment rank seven whose three-dimensional cubic kernel is base-point-free in $\CP^2$. By the Eisenbud--Levine--Khimshiashvili degree formula, the associated sphere map $S^2 \to S^2$ has topological degree $7$. This forces a critical point that can be perturbed within real cubic maps to create a negative-orientation branch, yielding a transverse nine-point real projective fiber while preserving positivity and separation of the dual functional. Evaluating the perturbed functional at these nine points and combining the resulting positivity condition with the Cayley--Bacharach relation contradicts the polarization inequality for $f$.
\end{abstract}

\maketitle

\section{Introduction}\label{sec:intro}

The relationship between nonnegativity, convexity, and sums of squares (SOS) is a central theme in real algebraic geometry and polynomial optimization. For integers $n \ge 1$ and $d \ge 1$, the space $\R[x_1,\dots,x_n]_{2d}$ of real homogeneous polynomials (forms) of degree $2d$ in $n$ variables contains three closed convex cones: the cone $P_{n,2d}$ of globally nonnegative forms, the cone $\Sigma_{n,2d}$ of SOS forms of degree $d$, and the cone $C_{n,2d}$ of convex forms,
\[
  C_{n,2d} := \bigl\{ f \in \R[x_1,\dots,x_n]_{2d} : \nabla^2 f(x) \succeq 0 \text{ for all } x \in \R^n \bigr\}.
\]
Every convex form of even degree $2d \ge 2$ is nonnegative: homogeneity gives $f(0) = 0$ and $f(-x) = f(x)$, whence convexity implies
\begin{equation}\label{eq:convex-nonneg}
  0 = f(0) \le \frac{f(x) + f(-x)}{2} = f(x) \qquad (x \in \R^n).
\end{equation}
Thus both $C_{n,2d}$ and $\Sigma_{n,2d}$ lie inside $P_{n,2d}$.

In a foundational 1888 paper, Hilbert~\cite{Hilbert1888} proved that $P_{n,2d} = \Sigma_{n,2d}$ if and only if $n \le 2$, $2d \le 2$, or $(n,2d) = (3,4)$. In every other case $\Sigma_{n,2d}$ is strictly contained in $P_{n,2d}$, with ternary sextics $(n,2d) = (3,6)$ and quaternary quartics $(n,2d) = (4,4)$ as the two minimal cases of strict inclusion. While testing membership in $P_{n,2d}$ is intractable in general, membership in $\Sigma_{n,2d}$ reduces to semidefinite programming. Motivated by this algorithmic and geometric gap, Parrilo asked in 2007 whether convexity is strong enough to guarantee an SOS decomposition—that is, whether $C_{n,2d} \subseteq \Sigma_{n,2d}$ holds for all $n$ and $d$.

Blekherman~\cite{Blekherman2009} answered Parrilo's question in the negative by comparing volumes of sections of polar bodies of orbitopes (building on~\cite{Blekherman2006}): for every fixed degree $2d \ge 4$, the cone $C_{n,2d}$ is asymptotically much larger than $\Sigma_{n,2d}$ as $n \to \infty$, so convex forms that are not SOS exist for sufficiently large $n$. More than a decade later, Saunderson~\cite{Saunderson2023} constructed the first explicit example, a convex quartic form in $272$ variables that is not an SOS.

At the opposite end of the dimension spectrum, Ahmadi and Parrilo~\cite{AhmadiParrilo2013} characterized the semidefinite-representable strengthening of convexity known as SOS-convexity, proving that every convex form in $\R[x_1,\dots,x_n]_{2d}$ is SOS-convex precisely in Hilbert's equality cases. In particular, for both $(3,6)$ and $(4,4)$, there exist convex forms whose convexity cannot be certified by an SOS Hessian. Whether such forms must nonetheless be SOS—and hence whether the inclusion $C_{n,2d} \subseteq \Sigma_{n,2d}$ holds strictly beyond Hilbert's regime—remained a prominent open question.

In 2019, El Khadir~\cite{ElKhadir2019} resolved the quaternary quartic case, proving that $C_{4,4} \subseteq \Sigma_{4,4}$ by combining a generalized Cauchy--Schwarz inequality for convex quartics with the geometry of the dual cone $\Sigma_{4,4}^*$. In the same work, he showed that an analogous strategy would settle ternary sextics $C_{3,6} \subseteq \Sigma_{3,6}$ conditionally on a conjecture of Blekherman asserting that the cubic kernel of every rank-seven extreme ray of $\Sigma_{3,6}^*$ contains a pencil of cubics intersecting in nine real points.

The main result of this paper establishes $C_{3,6} \subseteq \Sigma_{3,6}$ unconditionally.

\begin{theorem}\label{thm:main}
Let $f \in \R[x_1,x_2,x_3]_6$ be a convex ternary sextic, meaning that $\nabla^2 f(x) \succeq 0$ for every $x \in \R^3$. Then $f$ is an SOS:
\[
  f = \sum_{j=1}^r h_j^2 \qquad \text{for some } h_1,\dots,h_r \in \R[x_1,x_2,x_3]_3.
\]
In other words, $C_{3,6} \subseteq \Sigma_{3,6}$.
\end{theorem}

Combined with El Khadir's theorem for quaternary quartics~\cite{ElKhadir2019} and the Ahmadi--Parrilo separation theorem~\cite{AhmadiParrilo2013}, Theorem~\ref{thm:main} settles both minimal non-Hilbert cases and reveals a strict separation between certifying convexity and certifying nonnegativity via SOS.

\begin{corollary}\label{cor:minimal}
In both minimal non-Hilbert cases $(n,2d) \in \{(3,6),(4,4)\}$, every convex form is an SOS ($C_{n,2d} \subseteq \Sigma_{n,2d}$), even though there exist convex forms that are not SOS-convex.
\end{corollary}

\subsection*{Strategy of the proof}
Rather than proving that every individual rank-seven extreme ray of $\Sigma_{3,6}^*$ admits a totally real nine-point Cayley--Bacharach pencil in its cubic kernel, we exploit a topological obstruction to \emph{create} such a fiber by an arbitrarily small perturbation inside $\Sigma_{3,6}^*$. The proof is organized as follows:
\begin{enumerate}
  \item \emph{Convex polarization} (Section~\ref{sec:polarization}): Polarizing an elementary scalar identity yields an exact Hessian identity for any sextic form $f$, from which convexity implies the $(3,3)$-polarization bound $|Q_f(u,v)| \le \sqrt{f(u)f(v)}$ and a sharp inequality along every real cubic-tensor relation $\sum_i c_i v_i^{\otimes 3} = 0$.
  \item \emph{Dual reduction and sphere degree} (Section~\ref{sec:degree}): Assuming $f \in C_{3,6} \setminus \Sigma_{3,6}$, separation over a compact base of $\Sigma_{3,6}^*$ and Blekherman's classification of extreme rays~\cite{Blekherman2012} produce a rank-seven separating functional $L \in \Sigma_{3,6}^*$ whose $3$-dimensional cubic kernel $W = \ker B_L$ is base-point-free in $\CP^2$. Applying the Eisenbud--Levine--Khimshiashvili degree formula~\cite{EisenbudLevine1977,Khimshiashvili1977} to $\R[x_1,x_2,x_3]/(q_1,q_2,q_3)$ shows that the normalized sphere map $F_q \colon S^2 \to S^2$ of a basis $q = (q_1,q_2,q_3)$ of $W$ has topological degree $7$.
  \item \emph{Perturbation to a totally real fiber} (Section~\ref{sec:perturbation}): Since $\deg F_q = 7 \neq \pm 1$, the map $F_q$ has a critical point $a \in S^2$. A local cubic perturbation $\delta q(x) = \langle a,x\rangle^2 B x$ turns $a$ into a regular point of negative orientation while preserving base-point-freeness and $\deg F_{\tilde{q}} = 7$. A nearby regular value then has at least one negative-orientation preimage and hence at least nine real preimages; odd-degree antipodality and B\'ezout's theorem force a transverse fiber of exactly nine real projective points. Continuity of the rank-seven annihilator ensures that the perturbed functional $\tilde{L}$ remains in $\Sigma_{3,6}^*$ and still satisfies $\tilde{L}(f) < 0$.
  \item \emph{Cayley--Bacharach contradiction} (Section~\ref{sec:contradiction}): Evaluating sextics at the nine real points represents $\tilde{L}$ as a weighted sum of point evaluations, while cubic evaluation cuts out a hyperplane defined by a Cayley--Bacharach relation with all coefficients nonzero. Positivity of $\tilde{L}$ on squares bounds the unique negative weight against the remaining positive weights, and pairing this bound with the polarization inequality via Cauchy--Schwarz forces $\tilde{L}(f) \ge 0$, a contradiction.
\end{enumerate}

\subsection*{Notation}
From Section~\ref{sec:polarization} onward we work in three real variables $x = (x_1,x_2,x_3) \in \R^3$ and write $V_d := \R[x_1,x_2,x_3]_d$ for the space of ternary forms of degree $d$, so that $\dim V_3 = 10$ and $\dim V_6 = 28$. We abbreviate $\Sigma := \Sigma_{3,6} \subset V_6$ and write $\Sigma^* := \{L \in V_6^* : L(g) \ge 0 \text{ for all } g \in \Sigma\}$ for its dual cone. On $\R^3$, $\|x\|$ denotes the Euclidean norm, $\langle u, v \rangle = u^\top v$ the standard inner product, and $S^2 = \{x \in \R^3 : \|x\| = 1\}$ the unit sphere. For a symmetric matrix or symmetric bilinear form $M$, we write $M \succeq 0$ to indicate that $M$ is positive semidefinite.

\section{A Real Polarization Inequality for Convex Sextics}\label{sec:polarization}

We begin by deriving a real polarization inequality for convex sextics that translates the semidefiniteness of $\nabla^2 f$ into a constraint on linear relations among symmetric cubes of vectors.

Let $f \in V_6$, and let $T_f \colon (\R^3)^6 \to \R$ be the unique symmetric $6$-linear form polarizing $f$, characterized by
\[
  f(x) = T_f(x,x,x,x,x,x) \qquad (x \in \R^3).
\]
Define the $(3,3)$-polarization of $f$ by
\[
  Q_f(u,v) := T_f(u,u,u,v,v,v) \qquad (u,v \in \R^3).
\]
Then $Q_f$ is symmetric in $(u,v)$ and homogeneous of degree $3$ in each argument separately; in particular, $Q_f(u,-v) = -Q_f(u,v)$ and $Q_f(su, s^{-1}v) = Q_f(u,v)$ for all $s \in \R \setminus \{0\}$.

\begin{lemma}\label{lem:hessian-id}
For every sextic form $f \in V_6$ and all $u,v \in \R^3$,
\begin{equation}\label{eq:hessian-id}
  f(u) + f(v) - 2 Q_f(u,v)
  = \frac{1}{60} (u-v)^\top \bigl(\nabla^2 f(u) + \nabla^2 f(v) + \nabla^2 f(u+v)\bigr)(u-v).
\end{equation}
\end{lemma}

\begin{proof}
Both sides of~\eqref{eq:hessian-id} are linear in $f \in V_6$. Since sixth powers of linear forms $\{(\xi^\top x)^6 : \xi \in \R^3\}$ span $V_6$, it suffices to verify~\eqref{eq:hessian-id} for $f(x) = (\xi^\top x)^6$ with an arbitrary $\xi \in \R^3$. Setting $s := \xi^\top u$ and $t := \xi^\top v$, we have $f(u) = s^6$, $f(v) = t^6$, and $Q_f(u,v) = s^3 t^3$, so the left-hand side of~\eqref{eq:hessian-id} equals $(s^3 - t^3)^2$. On the other hand, $\nabla^2 f(x) = 30 (\xi^\top x)^4 \xi \xi^\top$, so for every $w \in \R^3$,
\[
  (u-v)^\top \nabla^2 f(w)(u-v) = 30 (\xi^\top w)^4 (s-t)^2.
\]
Summing over $w \in \{u,v,u+v\}$ and dividing by $60$ reduces the right-hand side of~\eqref{eq:hessian-id} to
\[
  \frac{1}{2}(s-t)^2 \bigl(s^4 + t^4 + (s+t)^4\bigr).
\]
Direct expansion gives
\begin{align*}
  \frac{1}{2}\bigl(s^4 + t^4 + (s+t)^4\bigr)
  &= \frac{1}{2}\bigl(2s^4 + 4s^3 t + 6s^2 t^2 + 4st^3 + 2t^4\bigr) \\
  &= (s^2 + st + t^2)^2,
\end{align*}
and multiplying by $(s-t)^2$ yields $(s^3 - t^3)^2$. Thus~\eqref{eq:hessian-id} holds identically.
\end{proof}

\begin{remark}
The proof of Lemma~\ref{lem:hessian-id} is independent of the number of variables: the identity~\eqref{eq:hessian-id} and its consequences below hold for every convex sextic in $\R[x_1,\dots,x_n]_6$ for any $n \ge 1$.
\end{remark}

\begin{proposition}[Generalized Cauchy--Schwarz inequality]\label{prop:gcs}
If $f \in V_6$ is convex, then $f(x) \ge 0$ for all $x \in \R^3$ and
\begin{equation}\label{eq:gcs}
  |Q_f(u,v)| \le \sqrt{f(u)f(v)} \qquad \text{for all } u,v \in \R^3.
\end{equation}
\end{proposition}

\begin{proof}
Nonnegativity of $f$ was noted in~\eqref{eq:convex-nonneg}. By convexity, $\nabla^2 f(w) \succeq 0$ for every $w \in \R^3$, so the right-hand side of~\eqref{eq:hessian-id} is nonnegative. Hence
\[
  2 Q_f(u,v) \le f(u) + f(v).
\]
Replacing $v$ by $-v$ and using $f(-v) = f(v)$ and $Q_f(u,-v) = -Q_f(u,v)$ yields $-2 Q_f(u,v) \le f(u) + f(v)$, and therefore
\[
  2 |Q_f(u,v)| \le f(u) + f(v).
\]
For any $s > 0$, substituting $(su, s^{-1}v)$ for $(u,v)$ and using the homogeneity of $Q_f$ and $f$ gives
\[
  2 |Q_f(u,v)| \le s^6 f(u) + s^{-6} f(v).
\]
Taking the infimum over $s > 0$ (letting $s \to \infty$ if $f(u) = 0$, or $s \to 0^+$ if $f(v) = 0$) yields $2|Q_f(u,v)| \le 2\sqrt{f(u)f(v)}$, which is~\eqref{eq:gcs}.
\end{proof}

Pairing~\eqref{eq:gcs} with a linear dependence among symmetric cubes of vectors yields the inequality we will later apply to a real Cayley--Bacharach relation.

\begin{corollary}\label{cor:tensor-ineq}
Let $f \in V_6$ be convex. If vectors $v_1,\dots,v_m \in \R^3$ and real scalars $c_1,\dots,c_m \in \R$ satisfy the cubic-tensor relation
\begin{equation}\label{eq:cubic-rel}
  \sum_{i=1}^m c_i v_i^{\otimes 3} = 0 \qquad \text{in } \Sym^3(\R^3),
\end{equation}
then for every $k \in \{1,\dots,m\}$,
\begin{equation}\label{eq:tensor-ineq}
  |c_k| \sqrt{f(v_k)} \le \sum_{i \neq k} |c_i| \sqrt{f(v_i)}.
\end{equation}
\end{corollary}

\begin{proof}
Fix $k \in \{1,\dots,m\}$. The symmetric trilinear map $(w_1,w_2,w_3) \mapsto T_f(v_k,v_k,v_k,w_1,w_2,w_3)$ induces a linear functional on $\Sym^3(\R^3)$ sending $v_i^{\otimes 3}$ to $Q_f(v_k,v_i)$. Applying this functional to~\eqref{eq:cubic-rel} gives
\[
  c_k f(v_k) + \sum_{i \neq k} c_i Q_f(v_k, v_i) = 0.
\]
By the triangle inequality and Proposition~\ref{prop:gcs},
\[
  |c_k| f(v_k) \le \sum_{i \neq k} |c_i| \, |Q_f(v_k,v_i)| \le \sqrt{f(v_k)} \sum_{i \neq k} |c_i| \sqrt{f(v_i)}.
\]
Dividing by $\sqrt{f(v_k)}$ when $f(v_k) > 0$ yields~\eqref{eq:tensor-ineq}; if $f(v_k) = 0$, the inequality holds trivially.
\end{proof}

\section{Rank-Seven Separating Functionals and the Degree-Seven Sphere Map}\label{sec:degree}

We now turn to the dual cone $\Sigma^*$ to analyze a hypothetical counterexample $f \in C_{3,6} \setminus \Sigma$. For each $L \in V_6^*$, define its \emph{cubic moment form} $B_L \colon V_3 \times V_3 \to \R$ by
\[
  B_L(p,q) := L(pq) \qquad (p,q \in V_3).
\]
Then $B_L$ is a symmetric bilinear form on the $10$-dimensional space $V_3$, and
\[
  L \in \Sigma^* \iff L(p^2) \ge 0 \text{ for all } p \in V_3 \iff B_L \succeq 0.
\]
Fix the monomial basis $m_1,\dots,m_{10}$ of $V_3$ and set
\[
  h := \sum_{j=1}^{10} m_j^2 \in \Sigma.
\]

\begin{lemma}\label{lem:rank7}
Suppose that $f \in C_{3,6} \setminus \Sigma$. Then there exists a linear functional $L \in \Sigma^*$ such that:
\begin{enumerate}
  \item $L(h) = 1$ and $L(f) < 0$;
  \item $\rank B_L = 7$, so the kernel $W := \ker B_L \subset V_3$ has dimension $3$;
  \item the cubic forms in $W$ have no common zero in $\CP^2$.
\end{enumerate}
\end{lemma}

\begin{proof}
Because $\Sigma \subset V_6$ is a closed convex cone (being a pointed cone generated by the compact set of squares of unit-norm cubics~\cite{Blekherman2012}) and $f \notin \Sigma$, the Hahn--Banach separation theorem yields a functional $L_0 \in \Sigma^*$ with $L_0(f) < 0$. Consider the slice
\[
  K := \{ L \in \Sigma^* : L(h) = 1 \}.
\]
Every monomial of degree $6$ is a product of two monomials of degree $3$, so the linear map $L \mapsto B_L$ from $V_6^*$ into the space of symmetric bilinear forms on $V_3$ is injective. In the basis $m_1,\dots,m_{10}$, this map sends $K$ onto a closed linear section of the compact set of $10 \times 10$ positive semidefinite matrices of trace $\sum_{j=1}^{10} L(m_j^2) = L(h) = 1$; hence $K$ is compact and convex. Moreover, $L_0(h) > 0$ (otherwise $\operatorname{tr}(B_{L_0}) = 0$ and $B_{L_0} \succeq 0$ would force $B_{L_0} = 0$, hence $L_0 = 0$, contradicting $L_0(f) < 0$), so $L_0/L_0(h) \in K$ takes a negative value on $f$.

Consequently, the linear functional $L \mapsto L(f)$ attains a strictly negative minimum on $K$, and its minimizing set is a nonempty compact exposed face of $K$. Choosing an extreme point $L$ of this minimizing face gives an extreme point of $K$, which spans an extreme ray of $\Sigma^*$ and satisfies $L(h) = 1$ and $L(f) < 0$.

By Blekherman's classification of the extreme rays of $\Sigma_{3,6}^*$~\cite[Theorem~1.6]{Blekherman2012} (see also~\cite{BHORs2012}), every extreme ray of $\Sigma^*$ has moment rank $1$ or $7$:
\begin{itemize}
  \item the extreme rays of moment rank $1$ are positive multiples of point evaluations $g \mapsto g(v)$ ($v \in \R^3 \setminus \{0\}$);
  \item for every extreme ray of moment rank $7$, the $3$-dimensional kernel $W = \ker B_L \subset V_3$ has no common zero in $\CP^2$.
\end{itemize}
Since $f \ge 0$ on $\R^3$, no positive point evaluation can satisfy $L(f) < 0$. Therefore $\rank B_L = 7$, $\dim W = 3$, and $W$ has no common zero in $\CP^2$.
\end{proof}

We next extract a topological invariant from the cubic kernel $W = \ker B_L$. Let $L \in \Sigma^*$ be as in Lemma~\ref{lem:rank7}, choose a basis $q_1,q_2,q_3$ of $W$, and form the homogeneous cubic map
\[
  q = (q_1,q_2,q_3) \colon \R^3 \longrightarrow \R^3.
\]
Since $q_1,q_2,q_3$ have no common zero in $\CP^2$, we have $q(x) \neq 0$ for all $x \in \R^3 \setminus \{0\}$, so the normalized sphere map
\[
  F_q \colon S^2 \longrightarrow S^2, \qquad F_q(x) := \frac{q(x)}{\|q(x)\|},
\]
is smooth.

\begin{proposition}\label{prop:deg7}
After replacing $q_1$ by $-q_1$ if necessary, the normalized sphere map $F_q \colon S^2 \to S^2$ has topological degree
\begin{equation}\label{eq:deg7}
  \deg F_q = 7.
\end{equation}
\end{proposition}

\begin{proof}
Let $I := (q_1,q_2,q_3) \subset \R[x_1,x_2,x_3]$ and consider the graded quotient algebra
\[
  A := \R[x_1,x_2,x_3]/I = \bigoplus_{d \ge 0} A_d.
\]
Because $q_1,q_2,q_3$ have no common zero in $\CP^2$, they form a homogeneous regular sequence in $\R[x_1,x_2,x_3]$, so $A$ is a homogeneous Artinian complete intersection and in particular a finite-dimensional graded Gorenstein algebra. By the Koszul resolution of $I$, the Hilbert series of $A$ is
\[
  \sum_{d \ge 0} (\dim A_d)\, t^d = \frac{(1-t^3)^3}{(1-t)^3} = (1 + t + t^2)^3,
\]
which gives the Hilbert function
\begin{equation}\label{eq:hilbert}
  (\dim A_0, \dim A_1, \dim A_2, \dim A_3, \dim A_4, \dim A_5, \dim A_6) = (1,3,6,7,6,3,1)
\end{equation}
and $A_d = 0$ for all $d > 6$. Its socle is the $1$-dimensional top component $A_6$, and the multiplication pairings $A_j \times A_{6-j} \to A_6$ are nondegenerate for every $0 \le j \le 6$.

Since $q_1,q_2,q_3 \in \ker B_L$, we have $L(q_i p) = B_L(q_i, p) = 0$ for all $p \in V_3$ and $i \in \{1,2,3\}$. Because $I_6 = q_1 V_3 + q_2 V_3 + q_3 V_3$, the functional $L$ vanishes on $I_6$ and therefore descends to a linear functional on $A_6$, which is nonzero since $L(h) = 1$. Extend it to a linear functional $\tau \colon A \to \R$ by setting $\tau|_{A_j} = 0$ for all $j \neq 6$, and define the symmetric bilinear pairing
\[
  \beta \colon A \times A \longrightarrow \R, \qquad \beta(a,b) := \tau(ab).
\]
Since $\tau|_{A_6} \neq 0$ and the pairings $A_j \times A_{6-j} \to A_6$ are nondegenerate, $\beta$ is nondegenerate. Moreover, the direct sum decomposition
\[
  A = (A_0 \oplus A_6) \oplus (A_1 \oplus A_5) \oplus (A_2 \oplus A_4) \oplus A_3
\]
is $\beta$-orthogonal because $\tau$ is supported in degree $6$. For each $j \in \{0,1,2\}$, both $A_j$ and $A_{6-j}$ are totally isotropic subspaces of equal dimension inside the nondegenerate space $A_j \oplus A_{6-j}$; hence the restriction of $\beta$ to $A_j \oplus A_{6-j}$ is hyperbolic and has signature $0$. On $A_3 = V_3/W$, we have $\beta([p],[r]) = L(pr) = B_L(p,r)$, which is the induced positive definite inner product on $V_3/\ker B_L$ of dimension $7$. Consequently,
\[
  \sgn(\beta) = \dim A_3 = 7.
\]

Now consider the Jacobian determinant $J_q := \det\bigl(\partial q_i / \partial x_j\bigr)_{1 \le i,j \le 3} \in V_6$. Since $A$ is a $0$-dimensional complete intersection, the class $[J_q] \in A_6$ is a nonzero generator of the socle~\cite{EisenbudLevine1977}. Replacing $q_1$ by $-q_1$ if necessary reverses the sign of $J_q$ while leaving $W$ and $I$ unchanged, so we may arrange $\tau([J_q]) > 0$. Since $A_d = 0$ for all $d > 6$, the maximal ideal $\mathfrak{m} = (x_1,x_2,x_3)$ satisfies $\mathfrak{m}^7 \subseteq I$, so the canonical map $A \to C_0^\infty(\R^3)/(q_1,q_2,q_3)$ is an isomorphism of finite-dimensional local algebras. By the Eisenbud--Levine--Khimshiashvili degree formula~\cite[Theorem~1.2]{EisenbudLevine1977} (see also~\cite{Khimshiashvili1977}), the local topological degree $\deg_0(q)$ of the map germ $q \colon (\R^3,0) \to (\R^3,0)$ equals the signature of $\beta$:
\[
  \deg_0(q) = \sgn(\beta) = 7.
\]
Finally, since $q$ is homogeneous and vanishes only at the origin in $\R^3$, the local degree $\deg_0(q)$ is by definition the topological degree of $x \mapsto q(x)/\|q(x)\|$ on a small sphere around $0$, which by homogeneity coincides with $F_q$ on $S^2$. Thus $\deg F_q = 7$.
\end{proof}

\section{Perturbing a Degree-Seven Cubic Map to a Totally Real Fiber}\label{sec:perturbation}

Having established that $\deg F_q = 7$, we now prove the central geometric step: this topological invariant guarantees arbitrarily small real cubic perturbations $\tilde{q}$ admitting a transverse nine-point real projective fiber, while preserving positivity and strict separation for the associated dual functional.

\begin{lemma}\label{lem:perturb}
Let $q = (q_1,q_2,q_3) \colon \R^3 \to \R^3$ be a homogeneous cubic map with no common zero in $\CP^2$ such that $\deg F_q = 7$. Then there exist arbitrarily small real homogeneous cubic perturbations $\tilde{q} = (\tilde{q}_1,\tilde{q}_2,\tilde{q}_3)$ such that:
\begin{enumerate}
  \item $\tilde{q}_1,\tilde{q}_2,\tilde{q}_3$ have no common zero in $\CP^2$;
  \item there exists $[\eta] \in \RP^2$ whose projective fiber $[\tilde{q}]^{-1}([\eta]) \subset \RP^2$ consists of nine distinct real points, at each of which the two cubics defining the fiber intersect transversely.
\end{enumerate}
\end{lemma}

\begin{proof}
We proceed in five steps.

\emph{Step 1: Existence of a critical point.}
The smooth map $F_q \colon S^2 \to S^2$ must have at least one critical point $a \in S^2$. Otherwise $F_q$ would be a local diffeomorphism between compact connected manifolds, hence a covering map. Because $S^2$ is simply connected, any connected covering of $S^2$ is a diffeomorphism and thus has degree $\pm 1$, contradicting $\deg F_q = 7$.

\emph{Step 2: Perturbing the tangent derivative at $a$.}
Write $q(a) = r b$ with $r := \|q(a)\| > 0$ and $b := F_q(a) \in S^2$. Since $a$ is a critical point of $F_q$, the differential $D(F_q)_a \colon T_a S^2 \to T_b S^2$ is singular. Define the linear form $\ell(x) := \langle a, x \rangle$, let $B \colon \R^3 \to \R^3$ be any linear map satisfying
\[
  Ba = 0 \qquad \text{and} \qquad B(T_a S^2) \subseteq T_b S^2,
\]
and consider the homogeneous cubic perturbation
\[
  \delta q(x) := \ell(x)^2 B x.
\]
Since $a \in S^2$, we have $\ell(a) = \|a\|^2 = 1$ and $\ell(v) = \langle a,v\rangle = 0$ for every $v \in T_a S^2$. Together with $Ba = 0$, this gives
\[
  \delta q(a) = 0 \qquad \text{and} \qquad D(\delta q)_a(v) = 2\ell(a)\ell(v)Ba + \ell(a)^2 Bv = Bv \quad (v \in T_a S^2).
\]
Let $\pi \colon \R^3 \setminus \{0\} \to S^2$ denote radial projection $\pi(y) = y/\|y\|$, whose differential at $rb$ is $D\pi_{rb}(w) = \frac{1}{r}\proj_{T_b S^2}(w)$. For $\tilde{q} := q + \delta q$, we have $\tilde{q}(a) = q(a) = rb$, so $F_{\tilde{q}}(a) = b$, and for every $v \in T_a S^2$,
\begin{equation}\label{eq:deriv-shift}
  D(F_{\tilde{q}})_a(v)
  = \frac{1}{r}\proj_{T_b S^2}\bigl(Dq_a(v) + Bv\bigr)
  = D(F_q)_a(v) + \frac{1}{r} Bv,
\end{equation}
because $Bv \in T_b S^2$. The restriction $B|_{T_a S^2}$ may be chosen to be any linear map $T_a S^2 \to T_b S^2$. In oriented orthonormal bases of $T_a S^2$ and $T_b S^2$, $D(F_q)_a$ is a singular $2 \times 2$ real matrix, and every singular $2 \times 2$ real matrix lies in the closure of the set of invertible $2 \times 2$ matrices with strictly negative determinant. By~\eqref{eq:deriv-shift}, we may therefore choose $B$ arbitrarily small so that $a$ becomes a regular point of $F_{\tilde{q}}$ with negative local orientation:
\[
  \det D(F_{\tilde{q}})_a < 0.
\]

\emph{Step 3: Preservation of base-point-freeness and global degree.}
On the compact unit sphere $S^5 = \{z \in \C^3 : \|z\| = 1\}$, the continuous function $z \mapsto \sum_{i=1}^3 |q_i(z)|^2$ is strictly positive by hypothesis and hence attains a positive minimum. For sufficiently small $B$, the straight-line homotopy $q_t := q + t\,\delta q$ ($t \in [0,1]$) maintains $\sum_{i=1}^3 |(q_t)_i(z)|^2 > 0$ on $S^5$; in particular, every $q_t$ has no common zero in $\CP^2$ (giving assertion~(1) at $t = 1$) and no nonzero real zero. The family $F_{q_t} \colon S^2 \to S^2$ ($t \in [0,1]$) is therefore a smooth homotopy from $F_q$ to $F_{\tilde{q}}$, whence
\begin{equation}\label{eq:deg7-tilde}
  \deg F_{\tilde{q}} = \deg F_q = 7.
\end{equation}

\emph{Step 4: Lower bound on real preimages.}
Because $D(F_{\tilde{q}})_a$ is invertible with negative determinant, the inverse function theorem provides an open neighborhood $U \subset S^2$ of $F_{\tilde{q}}(a) = b$ such that every $\eta \in U$ has a preimage near $a$ at which $F_{\tilde{q}}$ is orientation-reversing. By Sard's theorem, there exists a globally regular value $\eta \in U$ of $F_{\tilde{q}}$. Since $S^2$ is compact, the fiber $F_{\tilde{q}}^{-1}(\eta)$ is finite; let $N_+$ and $N_-$ denote the numbers of preimages in $F_{\tilde{q}}^{-1}(\eta)$ at which $F_{\tilde{q}}$ is orientation-preserving and orientation-reversing, respectively. Then $N_- \ge 1$ and~\eqref{eq:deg7-tilde} yields $N_+ - N_- = 7$, so
\begin{equation}\label{eq:lower-9}
  N_+ + N_- = 7 + 2N_- \ge 9.
\end{equation}

\emph{Step 5: Matching B\'ezout upper bound and transversality.}
Choose two linearly independent linear forms $\alpha_1,\alpha_2$ on $\R^3$ vanishing at $\eta$, and set
\[
  r_1 := \alpha_1 \circ \tilde{q}, \qquad r_2 := \alpha_2 \circ \tilde{q} \in \Span\{\tilde{q}_1,\tilde{q}_2,\tilde{q}_3\}.
\]
A point $[x] \in \CP^2$ lies in the complex projective fiber $[\tilde{q}]^{-1}([\eta])$ if and only if $r_1(x) = r_2(x) = 0$. The plane cubics $\{r_1 = 0\}$ and $\{r_2 = 0\}$ in $\CP^2$ share no common irreducible curve: otherwise, completing $\{r_1,r_2\}$ to a basis $\{r_1,r_2,r_3\}$ of $\Span\{\tilde{q}_1,\tilde{q}_2,\tilde{q}_3\}$, the cubic $\{r_3 = 0\}$ would intersect that curve in $\CP^2$, producing a common zero of $\tilde{q}_1,\tilde{q}_2,\tilde{q}_3$ in $\CP^2$ and contradicting~(1). By B\'ezout's theorem, $\{r_1 = r_2 = 0\} \subset \CP^2$ consists of at most $3 \cdot 3 = 9$ points counted with intersection multiplicity.

Because $\tilde{q}$ is homogeneous of odd degree $3$, we have $F_{\tilde{q}}(-x) = -F_{\tilde{q}}(x)$ for all $x \in S^2$. Hence each real projective point $[x] \in [\tilde{q}]^{-1}([\eta]) \subset \RP^2$ has a unique unit-sphere representative $x \in S^2$ satisfying $F_{\tilde{q}}(x) = \eta$ (while $-x$ maps to $-\eta$). Consequently, the number of distinct real projective points in $\{r_1 = r_2 = 0\}$ is precisely $N_+ + N_-$. Comparing~\eqref{eq:lower-9} with B\'ezout's upper bound forces $N_+ + N_- = 9$ (so $N_+ = 8$ and $N_- = 1$), and all nine points are distinct and real. Moreover, because $\alpha_1,\alpha_2$ form a basis of $\eta^\perp$, the map $(\alpha_1,\alpha_2)$ restricts to a linear isomorphism $T_\eta S^2 \xrightarrow{\sim} \R^2$. Since $\eta$ is a regular value of $F_{\tilde{q}}$, the differential $D(F_{\tilde{q}})_x \colon T_x S^2 \to T_\eta S^2$ is invertible at every preimage $x$, so $d(r_1,r_2)_x|_{T_x S^2}$ has rank $2$; hence $\{r_1 = 0\}$ and $\{r_2 = 0\}$ intersect transversely at each of the nine points.
\end{proof}

To apply Lemma~\ref{lem:perturb} to our separating functional $L$, we must verify that sufficiently small perturbations $\tilde{q}$ of $q$ still induce a positive semidefinite functional $\tilde{L} \in \Sigma^*$ separating $f$ from $\Sigma$.

\begin{proposition}\label{prop:perturbed-L}
Let $L \in \Sigma^*$ and $q = (q_1,q_2,q_3)$ be as in Lemma~\ref{lem:rank7} and Proposition~\ref{prop:deg7}. Then there exist a functional $\tilde{L} \in \Sigma^*$ and two cubic forms $r_1,r_2 \in \ker B_{\tilde{L}}$ such that:
\begin{enumerate}
  \item $\tilde{L}(f) < 0$;
  \item the plane cubics $\{r_1 = 0\}$ and $\{r_2 = 0\}$ intersect transversely in nine distinct real projective points in $\RP^2$.
\end{enumerate}
\end{proposition}

\begin{proof}
For any cubic map $\tilde{q} = (\tilde{q}_1,\tilde{q}_2,\tilde{q}_3)$ sufficiently close to $q$ in $V_3^3$, the forms $\tilde{q}_1,\tilde{q}_2,\tilde{q}_3$ remain linearly independent and base-point-free in $\CP^2$. Set
\[
  \widetilde{W} := \Span\{\tilde{q}_1,\tilde{q}_2,\tilde{q}_3\} \subset V_3,
  \qquad
  \tilde{I} := (\tilde{q}_1,\tilde{q}_2,\tilde{q}_3) \subset \R[x_1,x_2,x_3].
\]
Since $\tilde{q}_1,\tilde{q}_2,\tilde{q}_3$ again form a homogeneous regular sequence, $\R[x_1,x_2,x_3]/\tilde{I}$ has the same Hilbert function~\eqref{eq:hilbert}; in particular, $\dim(V_6/\tilde{I}_6) = 1$, so $\tilde{I}_6$ is the image of the linear map $V_3^3 \to V_6$, $(p_1,p_2,p_3) \mapsto \sum_{i=1}^3 \tilde{q}_i p_i$, of constant rank $27$ in a neighborhood of $q$. Its $1$-dimensional annihilator $\tilde{I}_6^\perp \subset V_6^*$ therefore varies continuously with $\tilde{q}$ in $\PP(V_6^*)$. Because $L \in I_6^\perp$ satisfies $L(h) = 1 \neq 0$, there is a unique generator $\tilde{L} \in \tilde{I}_6^\perp$ normalized by $\tilde{L}(h) = 1$ for all $\tilde{q}$ sufficiently close to $q$, and
\[
  \tilde{L} \longrightarrow L \qquad \text{as } \tilde{q} \longrightarrow q.
\]

Since $\tilde{L}$ annihilates $\tilde{I}_6 = \widetilde{W} \cdot V_3$, we have $\widetilde{W} \subseteq \ker B_{\tilde{L}}$, and since $\dim \widetilde{W} = 3$, it follows that
\begin{equation}\label{eq:rank-le-7}
  \rank B_{\tilde{L}} \le 10 - 3 = 7.
\end{equation}
On the other hand, the symmetric $10 \times 10$ matrix representing $B_L$ in the monomial basis of $V_3$ has seven strictly positive eigenvalues and three zero eigenvalues. By continuity of eigenvalues, for $\tilde{q}$ sufficiently close to $q$, the matrix of $B_{\tilde{L}}$ has at least seven strictly positive eigenvalues. Combined with~\eqref{eq:rank-le-7}, this forces $B_{\tilde{L}}$ to have exactly seven positive eigenvalues and three zero eigenvalues; in particular, $B_{\tilde{L}} \succeq 0$, so $\tilde{L} \in \Sigma^*$.

Finally, since $L(f) < 0$ and $\tilde{L} \to L$, we also have $\tilde{L}(f) < 0$ for all $\tilde{q}$ in a sufficiently small neighborhood of $q$. Applying Lemma~\ref{lem:perturb} inside this neighborhood yields $\tilde{q}$ and a projective fiber $[\tilde{q}]^{-1}([\eta]) \subset \RP^2$ cut out transversely in nine distinct real points by two linearly independent combinations $r_1,r_2 \in \widetilde{W} \subseteq \ker B_{\tilde{L}}$, establishing both~(1) and~(2).
\end{proof}

\section{Cayley--Bacharach Evaluation and Proof of Theorem~\ref{thm:main}}\label{sec:contradiction}

With the perturbed separating functional $\tilde{L}$ and its nine-point real fiber in hand, we represent $\tilde{L}$ by point evaluations, invoke the Cayley--Bacharach relation on cubics, and derive a contradiction with Corollary~\ref{cor:tensor-ineq}.

\begin{lemma}\label{lem:cb-eval}
Let $\tilde{L} \in \Sigma^*$ and $r_1,r_2 \in \ker B_{\tilde{L}}$ be as in Proposition~\ref{prop:perturbed-L}, and let $v_1,\dots,v_9 \in \R^3 \setminus \{0\}$ be real representatives of the nine transverse intersection points of $\{r_1 = 0\}$ and $\{r_2 = 0\}$ in $\RP^2$. Then:
\begin{enumerate}
  \item There exist real numbers $a_1,\dots,a_9 \in \R$ such that
  \begin{equation}\label{eq:L-eval}
    \tilde{L}(g) = \sum_{i=1}^9 a_i g(v_i) \qquad \text{for all } g \in V_6.
  \end{equation}
  \item There exist nonzero real scalars $c_1,\dots,c_9 \in \R \setminus \{0\}$, unique up to a common nonzero factor, such that
  \begin{equation}\label{eq:cb-tensor}
    \sum_{i=1}^9 c_i v_i^{\otimes 3} = 0 \qquad \text{in } \Sym^3(\R^3).
  \end{equation}
  \item On the hyperplane $H := \bigl\{t \in \R^9 : \sum_{i=1}^9 c_i t_i = 0\bigr\}$, the diagonal quadratic form with weights $a_i$ is positive semidefinite:
  \begin{equation}\label{eq:diag-psd}
    \sum_{i=1}^9 a_i t_i^2 \ge 0 \qquad \text{for all } t \in H.
  \end{equation}
\end{enumerate}
\end{lemma}

\begin{proof}
Let $J := (r_1,r_2) \subset \R[x_1,x_2,x_3]$. Because $r_1,r_2$ form a regular sequence in the Cohen--Macaulay ring $\R[x_1,x_2,x_3]$, the ideal $J$ is unmixed of codimension $2$ and hence saturated; since $\{r_1 = 0\}$ and $\{r_2 = 0\}$ intersect transversely at all nine points in $\CP^2$, the ideal $J$ is locally---and therefore globally---radical, so it is the homogeneous vanishing ideal of $\{[v_1],\dots,[v_9]\}$. The Koszul resolution of $J$ yields, for every degree $d \ge 0$, the exact sequence
\[
  0 \longrightarrow V_{d-6} \xrightarrow{\; p \mapsto (-r_2 p,\, r_1 p) \;} V_{d-3} \oplus V_{d-3} \xrightarrow{\; (p_1,p_2) \mapsto p_1 r_1 + p_2 r_2 \;} J_d \longrightarrow 0
\]
(with $V_k := 0$ for $k < 0$).

In degree $d = 6$, we obtain $\dim J_6 = 2 \dim V_3 - \dim V_0 = 2 \cdot 10 - 1 = 19$, so $\dim(V_6/J_6) = 28 - 19 = 9$. Because $J_6$ is the kernel of the evaluation map
\[
  \ev_6 \colon V_6 \longrightarrow \R^9, \qquad g \longmapsto \bigl(g(v_1),\dots,g(v_9)\bigr),
\]
it follows that $\ev_6$ is surjective and induces an isomorphism $V_6/J_6 \cong \R^9$. Since $r_1,r_2 \in \ker B_{\tilde{L}}$, the functional $\tilde{L}$ vanishes on $J_6 = r_1 V_3 + r_2 V_3$, and hence factors through $\ev_6$; this gives~\eqref{eq:L-eval}.

In degree $d = 3$, we have $\dim J_3 = 2$, so the cubic evaluation map
\[
  \ev_3 \colon V_3 \longrightarrow \R^9, \qquad p \longmapsto \bigl(p(v_1),\dots,p(v_9)\bigr),
\]
has kernel $J_3$ of dimension $2$ and image of dimension $10 - 2 = 8$. Thus $\im(\ev_3) \subset \R^9$ is a hyperplane, defined by a linear relation
\[
  \sum_{i=1}^9 c_i p(v_i) = 0 \qquad \text{for all } p \in V_3,
\]
with $c = (c_1,\dots,c_9) \in \R^9 \setminus \{0\}$ unique up to scaling. Identifying $V_3^*$ with $\Sym^3(\R^3)$ via point evaluation translates this identity into~\eqref{eq:cb-tensor}. Moreover, every $c_k$ is nonzero: if $c_k = 0$ for some $k$, then the $k$-th standard basis vector $e_k$ would lie in $H = \im(\ev_3)$, yielding a cubic $p \in V_3$ vanishing at the eight points $\{[v_i] : i \neq k\}$ but not at $[v_k]$, contradicting the classical Cayley--Bacharach theorem for two plane cubics~\cite{EisenbudGreenHarris1996}.

Finally, for any $t \in H = \im(\ev_3)$, choose $p \in V_3$ with $t_i = p(v_i)$ for $i = 1,\dots,9$. Since $\tilde{L} \in \Sigma^*$, equation~\eqref{eq:L-eval} applied to $g = p^2$ gives
\[
  \sum_{i=1}^9 a_i t_i^2 = \sum_{i=1}^9 a_i p(v_i)^2 = \tilde{L}(p^2) \ge 0,
\]
establishing~\eqref{eq:diag-psd}.
\end{proof}

We now combine Lemma~\ref{lem:cb-eval} with Corollary~\ref{cor:tensor-ineq} to complete the proof of the main theorem.

\begin{proof}[Proof of Theorem~\ref{thm:main}]
Suppose for contradiction that $f \in C_{3,6} \setminus \Sigma$. Applying Lemma~\ref{lem:rank7}, Proposition~\ref{prop:deg7}, Proposition~\ref{prop:perturbed-L}, and Lemma~\ref{lem:cb-eval}, we obtain $\tilde{L} \in \Sigma^*$ with $\tilde{L}(f) < 0$, points $v_1,\dots,v_9 \in \R^3 \setminus \{0\}$, weights $a_1,\dots,a_9 \in \R$, and nonzero scalars $c_1,\dots,c_9 \in \R \setminus \{0\}$ satisfying~\eqref{eq:L-eval}--\eqref{eq:diag-psd}.

If $a_i \ge 0$ for all $i = 1,\dots,9$, then $f \ge 0$ immediately implies
\[
  \tilde{L}(f) = \sum_{i=1}^9 a_i f(v_i) \ge 0,
\]
contradicting $\tilde{L}(f) < 0$.

Otherwise, after relabeling the nine points, we may assume $a_1 < 0$. We claim that
\begin{equation}\label{eq:ai-pos}
  a_i > 0 \qquad \text{for every } i \in \{2,\dots,9\}.
\end{equation}
Indeed, if $a_j \le 0$ for some $j \in \{2,\dots,9\}$, let $t \in \R^9$ be the vector with $t_1 = c_j$, $t_j = -c_1$, and $t_\ell = 0$ for $\ell \notin \{1,j\}$. Then $\sum_{i=1}^9 c_i t_i = c_1 c_j - c_j c_1 = 0$, so $t \in H$, yet
\[
  \sum_{i=1}^9 a_i t_i^2 = a_1 c_j^2 + a_j c_1^2 < 0
\]
because $a_1 < 0$, $c_j \neq 0$, and $a_j \le 0$. This contradicts~\eqref{eq:diag-psd}, proving~\eqref{eq:ai-pos}.

Define
\[
  S := \sum_{i=2}^9 \frac{c_i^2}{a_i} > 0,
\]
and consider the vector $t \in \R^9$ with coordinates
\[
  t_1 := 1, \qquad t_i := -\frac{c_1}{S}\,\frac{c_i}{a_i} \quad (i = 2,\dots,9).
\]
Then
\[
  \sum_{i=1}^9 c_i t_i = c_1 - \frac{c_1}{S}\sum_{i=2}^9 \frac{c_i^2}{a_i} = 0,
\]
so $t \in H$. Substituting $t$ into~\eqref{eq:diag-psd} yields
\begin{equation}\label{eq:a1-bound}
  0 \le a_1 + \sum_{i=2}^9 a_i t_i^2 = a_1 + \frac{c_1^2}{S^2} \sum_{i=2}^9 \frac{c_i^2}{a_i} = a_1 + \frac{c_1^2}{S}.
\end{equation}

On the other hand, applying Corollary~\ref{cor:tensor-ineq} to the cubic-tensor relation~\eqref{eq:cb-tensor} with $k = 1$ gives
\[
  |c_1|\sqrt{f(v_1)} \le \sum_{i=2}^9 |c_i|\sqrt{f(v_i)}.
\]
Squaring both sides and applying the Cauchy--Schwarz inequality with the positive weights $a_2,\dots,a_9$ yields
\begin{align*}
  c_1^2 f(v_1)
  &\le \left(\sum_{i=2}^9 \frac{|c_i|}{\sqrt{a_i}}\,\sqrt{a_i f(v_i)}\right)^2 \\
  &\le \left(\sum_{i=2}^9 \frac{c_i^2}{a_i}\right)\left(\sum_{i=2}^9 a_i f(v_i)\right)
  = S \sum_{i=2}^9 a_i f(v_i).
\end{align*}
Dividing by $S > 0$, we obtain
\[
  \sum_{i=2}^9 a_i f(v_i) \ge \frac{c_1^2}{S} f(v_1).
\]
Combining this bound with~\eqref{eq:a1-bound} and $f(v_1) \ge 0$, we conclude that
\[
  \tilde{L}(f) = a_1 f(v_1) + \sum_{i=2}^9 a_i f(v_i) \ge \left(a_1 + \frac{c_1^2}{S}\right) f(v_1) \ge 0.
\]
This contradicts $\tilde{L}(f) < 0$ and completes the proof of Theorem~\ref{thm:main}.
\end{proof}

\section{Concluding Remarks}\label{sec:remarks}

\begin{remark}[Density of totally real Cayley--Bacharach fibers]
Every perturbed functional $\tilde{L}$ constructed in Proposition~\ref{prop:perturbed-L} itself spans a rank-seven extreme ray of $\Sigma_{3,6}^*$: if $\tilde{L} = L_1 + L_2$ with $L_1,L_2 \in \Sigma_{3,6}^*$, then $\widetilde{W} = \ker B_{\tilde{L}} \subseteq \ker B_{L_1}$, so $L_1$ annihilates the codimension-$1$ subspace $\tilde{I}_6 = \widetilde{W}\cdot V_3 \subset V_6$ and is therefore a scalar multiple of $\tilde{L}$. Thus Lemma~\ref{lem:perturb} and Proposition~\ref{prop:perturbed-L} show that the rank-seven extreme rays whose cubic kernel contains two cubics meeting transversely in nine real points are dense in the locus of rank-seven extreme rays of $\Sigma_{3,6}^*$. This density suffices to rule out convex counterexamples without deciding whether every individual rank-seven extreme ray admits such a pencil~\cite{ElKhadir2019}.
\end{remark}

\begin{remark}[Minimal non-SOS convex forms]
With both minimal Hilbert cases $(3,6)$ and $(4,4)$ now known to satisfy $C_{n,2d} \subseteq \Sigma_{n,2d}$, determining the smallest pair $(n,2d)$ for which $C_{n,2d} \not\subseteq \Sigma_{n,2d}$ remains open. The smallest known explicit example is Saunderson's quartic form in $n = 272$ variables~\cite{Saunderson2023}, while the next unexplored low-dimensional cases are $(n,2d) = (3,8)$, $(4,6)$, and $(5,4)$.
\end{remark}

\section*{Acknowledgements}
The authors acknowledge the use of GPT-6 Astra in mathematical development and reasoning of this paper.
Both GPT-6 Astra and Gemini 4 Neon were employed for manuscript drafting and polishing.
The authors are solely responsible for the final content, analysis, and conclusions.

\section*{Funding}
The authors were supported by grant 2023YFA1009401 from the National Key R\&D Program of China and grant 12171324 from the National Natural Science Foundation of China.

\end{document}